%% file: perfect-odd-bh.tex
\documentclass[11pt]{amsart}
\usepackage[margin=1.1in]{geometry}
\usepackage{amssymb,amsmath,amsthm,mathtools}
\usepackage[hidelinks]{hyperref}
\hypersetup{
  pdftitle={Perfect Bh sets of odd order: a classification for h=3 and finiteness for every fixed odd h >= 3},
  pdfauthor={Austin Latour}
}

\newtheorem{theorem}{Theorem}[section]
\newtheorem{lemma}[theorem]{Lemma}
\newtheorem{proposition}[theorem]{Proposition}

\theoremstyle{definition}
\newtheorem{definition}[theorem]{Definition}
\theoremstyle{remark}
\newtheorem{remark}[theorem]{Remark}

\newcommand{\Z}{\mathbb{Z}}
\newcommand{\Q}{\mathbb{Q}}
\newcommand{\supp}{\operatorname{supp}}
\newcommand{\T}{T}
\newcommand{\HypF}{{}_3F_2}
\newcommand{\doi}[1]{{\def\UrlBreaks{\do\/\do-}\urlstyle{same}\href{https://doi.org/#1}{doi:\nolinkurl{#1}}}}

\title[Perfect $B_h$ sets of odd order]{Perfect $B_h$ sets of odd order:\\ a classification for $h=3$ and finiteness for every fixed odd $h\ge3$}

\author{Austin Latour}
\address{Independent researcher, Nashville, TN, USA}
\email{latour.austin@gmail.com}

\subjclass[2020]{Primary 11B13; Secondary 05B40, 52C22, 94B25, 11D75}
\keywords{$B_h$ sets, Sidon sets, perfect codes, lattice tilings, anticodes, continuous dual Hahn polynomials, $S$-parts of polynomial values}

\begin{document}

\begin{abstract}
A subset $A$ of a finite abelian group $G$ is a $B_h$ set if all sums of $h$ elements of $A$, repetitions allowed, are distinct. Following Kova\v{c}evi\'c and Tan, a $B_{2r-1}$ set is \emph{perfect} if moreover $rA-(r-1)A=G$; equivalently, the balanced anticode $\Delta^n_r-\Delta^n_{r-1}$ tiles $\Z^n$ by a lattice, where $n=|A|-1$. Such tilings exist for $n\in\{1,2\}$ and every $r$, and Kova\v{c}evi\'c conjectured that there are no others with $r\ge2$. We prove that a perfect $B_3$ set has at most three elements, so that $\Delta^n_2-\Delta^n_1$ admits a lattice tiling of $\Z^n$ if and only if $n\le2$. Our proof recovers the lattice classification in ranks $n\le8$, where Schubr has excluded even arbitrary translational tilings in ranks $3$ through $8$, and extends the lattice exclusion to every $n\ge9$. For every fixed $r\ge2$ we prove that perfect $B_{2r-1}$ sets have bounded size, so that $\Delta^n_r-\Delta^n_{r-1}$ admits no lattice tiling of $\Z^n$ for all sufficiently large $n$. The second proof combines a rigid combinatorial structure forced on the representations of each shift with arithmetic of the volume polynomial $|\Delta^n_r-\Delta^n_{r-1}|$, which we identify with a continuous dual Hahn polynomial, and Ridout's $p$-adic Roth theorem in the form of a bound for $S$-parts of polynomial values. The resulting threshold is ineffective.
\end{abstract}

\maketitle
\enlargethispage{2pt}

\input{sections/intro}
\input{sections/prelim}
\input{sections/rows}
\input{sections/b3}
\input{sections/poly}
\input{sections/main-proof}

\section*{Acknowledgements and disclosure}
The author is an independent researcher. The author initiated and directed this investigation and carried it out on the author's own resources, deciding to sustain extended unattended computational and AI-assisted runs, setting their objectives and success criteria, and steering them as results came in. Starting from Erd\H{o}s Problem \#241, the author proposed examining how the largest of three labels and the gaps between them determine a triple sum. That led to the finite layout experiments, and the perfect-set questions treated here arose in the course of the AI-assisted investigation the author directed. The proofs were first found with OpenAI Codex (Codex Astra). They were checked by further AI systems, including Anthropic's Claude---which also prepared this manuscript, carried out the computations in Remark~\ref{rem:checks}, and wrote the initial Lean formalizations of Theorem~\ref{thm:b3} and, conditionally as described in Remark~\ref{rem:lean13}, of Theorem~\ref{thm:main}---and Google's Gemini (Antigravity), which added the direct $\Delta^n_2-\Delta^n_1$ tiling formalization and assisted with verification and packaging checks. The author takes full responsibility for the content.

\end{document}

%% file: sections/intro.tex
\section{Introduction}

Let $G$ be a finite abelian group and $h\ge1$. A set $A\subseteq G$ is a \emph{$B_h$ set} if the sums $a_1+\dots+a_h$ with $a_1,\dots,a_h\in A$ are distinct for distinct multisets $\{a_1,\dots,a_h\}$. Bounding the size of $B_h$ sets is a classical problem; for $h=3$ in the integers it is Erd\H{o}s Problem \#241 \cite{erdosproblems241}. Kova\v{c}evi\'c and Tan \cite{KT} studied $B_h$ sets in abelian groups through lattice packings of discrete simplices
\[
  \Delta^n_h=\{x\in\Z^n: x_i\ge0,\ x_1+\dots+x_n\le h\}.
\]
After translating one element of $A=\{a_0,\dots,a_n\}$ to $0$, the map $\Z^n\to G$, $e_i\mapsto a_i$, identifies $B_h$ sets of size $n+1$ with lattice packings of $\Delta^n_h$ \cite{K14,KT,KT18}. The extremal case of a \emph{tiling} is the analogue of a perfect code. For even order $h=2r$ the natural tile is $\Delta^n_r-\Delta^n_r$; for odd order $h=2r-1$ it is the balanced anticode $\Delta^n_r-\Delta^n_{r-1}$. Kova\v{c}evi\'c and Tan call the sets corresponding to tilings by $\Delta^n_r-\Delta^n_r$ \emph{perfect $B_{2r}$ sets}, propose \cite[\S3.1]{KT} the analogous definition of perfect $B_{2r-1}$ sets via $\Delta^n_r-\Delta^n_{r-1}$, and record that perfect $B_{2r-1}$ sets exist for $n\in\{1,2\}$ and every $r\ge1$, and for $r=1$ and every $n$; they note that whether these are the only cases is not known. We work with the following group-theoretic form of the definition; Lemma~\ref{lem:tiling} shows that it is equivalent.

\begin{definition}
Let $r\ge1$. A set $A\subseteq G$ is a \emph{perfect $B_{2r-1}$ set} if it is a $B_{2r-1}$ set and $rA-(r-1)A=G$.
\end{definition}

For $r=1$ the perfect sets are exactly $A=G$, so the question concerns $r\ge2$. Our first result settles the smallest case completely.

\begin{theorem}\label{thm:b3}
Let $k\ge1$. There exist a finite abelian group $G$ and a perfect $B_3$ set $A\subseteq G$ with $|A|=k$ if and only if $k\in\{1,2,3\}$. Equivalently, for $n\ge1$ the set $\Delta^n_2-\Delta^n_1$ admits a lattice tiling of $\Z^n$ if and only if $n\in\{1,2\}$.
\end{theorem}

Our second result treats every odd order, at the cost of an ineffective threshold.

\begin{theorem}\label{thm:main}
Fix $r\ge2$. There is $k_0(r)$ such that no finite abelian group contains a perfect $B_{2r-1}$ set of size $k\ge k_0(r)$. Equivalently, $\Delta^n_r-\Delta^n_{r-1}$ admits no lattice tiling of $\Z^n$ for $n\ge k_0(r)-1$.
\end{theorem}

Kova\v{c}evi\'c conjectured \cite[Conj.~3.9]{K14} that diameter-perfect codes of minimum distance $2r$ in this setting, of which lattice tilings by $\Delta^n_r-\Delta^n_{r-1}$ are examples, exist only in the cases listed above. Previous results go in the direction where the size $k=n+1$ is fixed and $h$ grows. For fixed $n\ge3$ there are no tilings once $r$ is large enough: see \cite[Thm.~3.7]{K14} for the even tile, the remark after \cite[Conj.~3.9]{K14} for the odd tile, and \cite[Thm.~10 and the closing remark in the proof of Thm.~11]{KT18}; for the odd tile this is stated in these sources without proof. In dimension three Kova\v{c}evi\'c recently showed that perfect $B_h$ sets of size $4$ exist only for $h\in\{1,2\}$ \cite[Cor.~6.2]{K26}. Theorem~\ref{thm:b3} gives a uniform, computer-free proof of the lattice classification through rank eight, where Schubr \cite[Thm.~8.1]{Schubr} has excluded all translational tilings for $3\le n\le8$, and excludes lattice tilings in every rank $n\ge9$. Schubr's subsequent classification of maximum diameter-three anticodes in every rank \cite[Thm.~1.2]{SchubrAnticode} identifies the balanced anticode as a maximizer. Theorem~\ref{thm:main} works in the other direction, with $h$ fixed and the size growing. It leaves for each odd $h\ge5$ only a finite, but unspecified, range of sizes to examine.

\begin{remark}
(a) The constant $k_0(r)$ in Theorem~\ref{thm:main} is ineffective, because the proof rests on Ridout's theorem through Theorem~\ref{thm:BEG}. The proof of Theorem~\ref{thm:b3} is elementary and effective.
(b) Both theorems concern lattice tilings, equivalently perfect sets in groups. Non-lattice tilings are not addressed here, except that \cite{Schubr} covers them for $h=3$ and $n\le8$.
(c) The even orders $h=2r$, where the tile is $\Delta^n_r-\Delta^n_r$, are not treated here. Our argument uses the asymmetry between the $r$ positive and $r-1$ negative terms in an essential way (Lemma~\ref{lem:goodshift}).
(d) Neither theorem bears directly on the size of the largest $B_3$ set in $\{1,\dots,N\}$.
\end{remark}

\subsection*{Outline}
Section~\ref{sec:prelim} sets up signed words and the equivalence with tilings. Section~\ref{sec:rows} proves the structural lemma behind both theorems: for a shift $t$ outside $(r-1)A-(r-1)A$, the representations $t=P-Q$ by two $r$-fold sums partition $A$ on each side, and summing them gives $m_tt\in e_tA-e_tA$ for an \emph{excess} $e_t$ whose total over all $t$ is known. Section~\ref{sec:b3} proves Theorem~\ref{thm:b3}. Section~\ref{sec:poly} studies the volume polynomial, and Section~\ref{sec:main} proves Theorem~\ref{thm:main}.

%% file: sections/prelim.tex
\section{Signed words and tilings}\label{sec:prelim}

Throughout, $G$ is a finite abelian group, $A\subseteq G$ has $k$ elements, and $N=|G|$. A \emph{multiset on $A$} is a function $P\colon A\to\Z_{\ge0}$; its size is $|P|=\sum_aP(a)$, its support is $\supp P=\{a:P(a)>0\}$, and its sum is $\sigma(P)=\sum_aP(a)a\in G$. For $j\ge0$ we write $jA=\{\sigma(P):|P|=j\}$, with $0A=\{0\}$.

A \emph{signed word} is an ordered pair $(P,Q)$ of multisets on $A$; it is \emph{reduced} if $\supp P\cap\supp Q=\emptyset$. Its \emph{type} is $(|P|,|Q|)$ and its \emph{value} is $\sigma(P)-\sigma(Q)$. Let $W_r$ be the set of reduced words of types $(j+1,j)$ with $0\le j\le r-1$.

\begin{lemma}\label{lem:inj}
Let $A$ be a $B_{2r-1}$ set. Then distinct words in $W_r$ have distinct values. Moreover $rA-(r-1)A$ is the set of values of $W_r$.
\end{lemma}

\begin{proof}
Suppose $(P,Q)$ and $(P',Q')$ in $W_r$, of types $(j+1,j)$ and $(j'+1,j')$, have equal values. Then $\sigma(P+Q')=\sigma(P'+Q)$, where both multisets have size $j+j'+1\le2r-1$. Adding $2r-2-j-j'$ copies of one fixed element to both and applying the $B_{2r-1}$ property gives $P+Q'=P'+Q$. Since $\supp P\cap\supp Q=\emptyset$, this gives $P\le P'$; symmetrically $P'\le P$. Thus $P=P'$ and then $Q=Q'$. For the second claim, cancelling the common part of $P$ and $Q$ in a word of type $(r,r-1)$ yields a word in $W_r$ with the same value, and conversely a word of type $(j+1,j)$ can be padded by $r-1-j$ copies of one element on both sides.
\end{proof}

Fix an ordering $A=\{a_0,\dots,a_n\}$, $n=k-1$, and let $\T^n_r=\Delta^n_r-\Delta^n_{r-1}\subseteq\Z^n$. For $v\in\Z^n$ write $v=v^+-v^-$ with $v^\pm\ge0$ of disjoint supports and $|v^\pm|$ for their coordinate sums. Since $\alpha\ge v^+$ and $\beta\ge v^-$ whenever $v=\alpha-\beta$ with $\alpha,\beta\ge0$,
\begin{equation}\label{eq:T}
  \T^n_r=\{v\in\Z^n:\ |v^+|\le r,\ |v^-|\le r-1\}.
\end{equation}
Given $v\in\T^n_r$, place $v^+$ and $v^-$ on $a_1,\dots,a_n$, and add copies of $a_0$ to the negative side if $|v^+|>|v^-|$, or to the positive side otherwise, until the type is $(j+1,j)$. By \eqref{eq:T} this gives $j\le r-1$, and deleting $a_0$ inverts the construction. Hence $v\mapsto(P_v,Q_v)$ is a bijection $\T^n_r\to W_r$. If $a_0=0$, its value is $\phi(v)=\sum_iv_ia_i$.

\begin{lemma}\label{lem:tiling}
Let $r\ge1$ and $n\ge1$. There is a lattice $L\subseteq\Z^n$ such that $\T^n_r+L=\Z^n$ with every point covered once if and only if some finite abelian group contains a perfect $B_{2r-1}$ set of size $n+1$.
\end{lemma}

\begin{proof}
Here a lattice means a subgroup of $\Z^n$. Being a perfect $B_{2r-1}$ set is invariant under translation, since $rA-(r-1)A$ is shifted by the translate, so we may assume $a_0=0$. If $A$ is perfect, then by Lemma~\ref{lem:inj} and the bijection above, $\phi$ maps $\T^n_r$ bijectively onto $rA-(r-1)A=G$. In particular $\phi\colon\Z^n\to G$ is onto, and $\T^n_r$ is a complete system of residues modulo $L=\ker\phi$.

Conversely, let $\T^n_r$ tile with lattice $L$. Then $L$ has finite index $|\T^n_r|$, since $\T^n_r$ is a complete residue system, $G=\Z^n/L$ is finite, and with $a_0=0$, $a_i=e_i+L$, the map $\phi$ is the quotient map. It is bijective on $\T^n_r$, so $rA-(r-1)A=G$, and the $a_i$ are distinct since $0,e_1,\dots,e_n\in\T^n_r$ and $\phi$ is injective on $\T^n_r$. Suppose two distinct multisets of size $2r-1$ on $A$ have equal sums. Their exponent vectors in $\Z^n$, with the $a_0$-coordinate dropped, are distinct points $\alpha,\alpha'\in\Delta^n_{2r-1}$ (the multiplicity of $a_0$ is determined by the total size $2r-1$), so $x=\alpha-\alpha'\in L\setminus\{0\}$, $|x^+|\le2r-1$ and $|x^-|\le2r-1$. Choose $y^+\le x^+$ with $|y^+|=\min(r,|x^+|)$ and $z^+\le x^-$ with $|z^+|=\min(r,|x^-|)$, and put $y^-=x^--z^+$, $z^-=x^+-y^+$. Then $|y^-|,|z^-|\le r-1$, so $y=y^+-y^-$ and $z=z^+-z^-$ lie in $\T^n_r$ by \eqref{eq:T}, and $y-z=x$; here $y\ne z$ because $x\ne0$. Two distinct points of $\T^n_r$ would then be congruent modulo $L$, a contradiction. Hence $A$ is a $B_{2r-1}$ set.
\end{proof}

\begin{lemma}\label{lem:volume}
If $A$ is a perfect $B_{2r-1}$ set of size $k$, then $N=|W_r|=N_r(k)$, where
\[
  N_r(k)=[x^ry^{r-1}]\,\frac{(1-xy)^{k-1}}{(1-x)^k(1-y)^k}.
\]
In particular $N_r(k)=\binom{k}{r}\binom{k-r}{r-1}+O(k^{2r-2})=\frac{k^{2r-1}}{r!\,(r-1)!}+O(k^{2r-2})$.
\end{lemma}

\begin{proof}
The first equality is Lemma~\ref{lem:inj}. For the count, each element of $A$ contributes to a reduced word the factor $1+\frac{x}{1-x}+\frac{y}{1-y}=\frac{1-xy}{(1-x)(1-y)}$, recording whether it is absent, positive or negative, and the coefficient of $x^{j+1}y^j$ in the product counts words of type $(j+1,j)$. Summing over $0\le j\le r-1$ is the same as multiplying by $(1-xy)^{-1}$ and extracting $[x^ry^{r-1}]$. The words with $2r-1$ distinct elements number $\binom{k}{r}\binom{k-r}{r-1}$, and all others have at most $2r-2$ distinct elements.
\end{proof}

%% file: sections/rows.tex
\section{Representations of a shift}\label{sec:rows}

Throughout this section and in the proofs of Theorems~\ref{thm:b3} and~\ref{thm:main}, $r\ge2$, $A$ is a perfect $B_{2r-1}$ set of size $k$ in $G$, and
\[
  D=(r-1)A-(r-1)A,\qquad |D|\le\binom{k+r-2}{r-1}^2=O(k^{2r-2}).
\]
Note $D=-D$. For $t\in G$ let $R_t$ be the set of pairs $(P,Q)$ of multisets of size $r$ on $A$ with $\sigma(P)-\sigma(Q)=t$. We call the elements of $R_t$ the \emph{rows} of $t$.

\begin{lemma}\label{lem:rows}
Let $t\in G\setminus D$. Then:
\begin{enumerate}
\item every row $(P,Q)\in R_t$ is reduced;
\item distinct rows have disjoint positive supports and disjoint negative supports;
\item every $a\in A$ lies in the positive support of exactly one row and in the negative support of exactly one row.
\end{enumerate}
Consequently, if $m_t=|R_t|$ and
\[
  e_t=\sum_{(P,Q)\in R_t}\bigl(r-|\supp P|\bigr),
\]
then $rm_t=k+e_t$, also $e_t=\sum_{(P,Q)\in R_t}(r-|\supp Q|)$, and
\begin{equation}\label{eq:sum}
  m_t\,t\in e_tA-e_tA.
\end{equation}
\end{lemma}

\begin{proof}
(1) If $a\in\supp P\cap\supp Q$, removing one copy of $a$ from each side shows $t\in D$.

(2) Let $(P,Q)\ne(P',Q')$ be rows and suppose $a\in\supp P\cap\supp P'$. Removing one copy of $a$ from $P$ and from $P'$, we see that $(Q,P-a)$ and $(Q',P'-a)$ are reduced words of type $(r,r-1)$, by (1), with the same value $a-t$. By Lemma~\ref{lem:inj} they coincide, so $(P,Q)=(P',Q')$, a contradiction. Negative supports are handled the same way.

(3) Let $a\in A$. By perfection $t+a=\sigma(P)-\sigma(Q_0)$ with $|P|=r$ and $|Q_0|=r-1$, so $(P,Q_0+a)\in R_t$ has $a$ in its negative support. Since $-t\notin D$, the same argument gives $(P'',Q'')\in R_{-t}$ with $a\in\supp Q''$, and then $(Q'',P'')\in R_t$ has $a$ in its positive support. Uniqueness is (2).

By (3), $\sum_{R_t}|\supp P|=k=\sum_{R_t}|\supp Q|$, while $\sum_{R_t}|P|=rm_t=\sum_{R_t}|Q|$. This gives both expressions for $e_t$. Finally, let $E^+$ be the multiset obtained from $\sum_{R_t}P$ by removing one copy of each element of $A$, and define $E^-$ from $\sum_{R_t}Q$ in the same way. By (3) these are multisets of size $e_t$, and summing the rows gives $m_tt=\sigma(E^+)-\sigma(E^-)$.
\end{proof}

\begin{lemma}\label{lem:goodshift}
If $P,Q$ are multisets of size $r$ on $A$ with disjoint supports, then $\sigma(P)-\sigma(Q)\notin D$. Consequently
\[
  \sum_{t\in G\setminus D}e_t=\mathcal{E}_r(k):=\sum_{(P,Q)}\bigl(r-|\supp P|\bigr),
\]
the sum over all pairs of multisets of size $r$ on $A$ with disjoint supports.
\end{lemma}

\begin{proof}
Suppose $\sigma(P)-\sigma(Q)=\sigma(P')-\sigma(Q')$ with $|P'|=|Q'|=r-1$. Then $\sigma(P+Q')=\sigma(P'+Q)$, with both multisets of size $2r-1$, so $P+Q'=P'+Q$. As $\supp P\cap\supp Q=\emptyset$, this forces $P\le P'$, which is impossible since $|P|=r>|P'|$. Hence each such pair is a row of a shift outside $D$, and conversely every row of such a shift is such a pair by Lemma~\ref{lem:rows}(1).
\end{proof}

\begin{lemma}\label{lem:budget}
We have $\mathcal{E}_2(k)=k\binom{k}{2}$, and for every $r\ge2$
\[
  \mathcal{E}_r(k)=\frac{k^{2r-1}}{(r-2)!\,r!}+O(k^{2r-2})=(r-1)N_r(k)+O(k^{2r-2}).
\]
\end{lemma}

\begin{proof}
A pair contributes to $\mathcal{E}_r(k)$ only if $|\supp P|\le r-1$. Those with $2r-1$ distinct elements have one element of $P$ doubled, $r-2$ further distinct elements in $P$, and $r$ distinct elements in $Q$, contributing weight $1$. There are $k\binom{k-1}{r-2}\binom{k-r+1}{r}$ of them. All other contributing pairs involve at most $2r-2$ distinct elements and have weight at most $r-1$. For $r=2$ the contributing pairs are exactly $P=\{b,b\}$ with $Q$ any $2$-multiset on $A\setminus\{b\}$. The last equality follows from Lemma~\ref{lem:volume}, since $\frac{(r-1)!}{(r-2)!}=r-1$.
\end{proof}

%% file: sections/b3.tex
\section{Perfect \texorpdfstring{$B_3$}{B3} sets}\label{sec:b3}

Here $r=2$, so $D=A-A$, $N=N_2(k)$ and $\mathcal{E}_2(k)=k\binom{k}{2}$. Since a $B_3$ set is a $B_2$ set, all nonzero differences $a-b$ with $a\neq b$ in $A$ are distinct and
\[
  |D|=k^2-k+1,\qquad N=k+k\binom{k}{2}=\frac{k(k^2-k+2)}{2}.
\]
By Lemma~\ref{lem:rows}, for each $t\notin D$ we have $e_t\equiv k\pmod 2$ and $m_t=(k+e_t)/2$, and by Lemma~\ref{lem:goodshift}
\begin{equation}\label{eq:b3budget}
  \sum_{t\notin D}e_t=N-k,\qquad |G\setminus D|=N-|D|.
\end{equation}

\begin{lemma}\label{lem:subgroup}
Let $A$ be a $B_3$ set in $G$ and $H\le G$ a subgroup. Then $|(D\setminus\{0\})\cap H|\le|H|/2$.
\end{lemma}

\begin{proof}
Let $d=|(D\setminus\{0\})\cap H|$ and assume $d>0$. Then some coset $C$ of $H$ contains $s\ge2$ elements of $A$; let $A_C=A\cap C$. Each element of $(D\setminus\{0\})\cap H$ is $b-c$ for a unique ordered pair $b\neq c$ in $A$. Consider the $sd$ expressions $a+b-c$ with $a\in A_C$ and $b-c\in(D\setminus\{0\})\cap H$; all of them lie in $C$. Discard the $s(s-1)$ expressions with $c=a$. The remaining expressions are proper, that is, $c\notin\{a,b\}$. By the $B_3$ property, a proper value $a+b-c$ determines $\{a,b\}$ and $c$, and it is not in $A$ (if $a+b-c=x\in A$ then $\{a,b\}=\{x,c\}$). Two remaining expressions therefore coincide only when they exchange $a$ and $b$, which requires $a,b,c\in A_C$ to be distinct; this happens for $s(s-1)(s-2)/2$ pairs. Hence $C$ contains at least
\[
  sd-s(s-1)-\tfrac12s(s-1)(s-2)+s=sd-\tfrac12s^2(s-1)+s
\]
elements. For $s=2$ this equals $2d$. For $s\ge3$ the $s(s-1)$ differences inside $A_C$ are distinct elements of $(D\setminus\{0\})\cap H$, so $d\ge s(s-1)$, and then the bound exceeds $2d$ by at least $(s-2)s(s-1)-\frac12s^2(s-1)+s=\frac12s(s-2)(s-3)\ge0$. In all cases $|H|=|C|\ge2d$.
\end{proof}

\begin{proof}[Proof of Theorem~\ref{thm:b3}]
\emph{Existence.} $\{0\}$ in the trivial group; $\{0,1\}$ in $\Z/4$; and $\{(0,0),(0,1),(1,2)\}$ in $\Z/2\times\Z/6$, where one checks directly that the ten sums of three elements are distinct and $N_2(3)=12$ gives $2A-A=G$ by Lemma~\ref{lem:inj}. Now let $k\ge4$.

\emph{Even $k=2u$.} Then each $e_t$ is even. Let $E_0$ be the number of $t\notin D$ with $e_t=0$. By \eqref{eq:sum} these satisfy $ut=0$, and $t\ne0$, so $E_0\le|G[u]|-1$, where $G[u]=\{x:ux=0\}$. Every other $t\notin D$ has $e_t\ge2$, so by \eqref{eq:b3budget} $E_0\ge N-|D|-\frac{N-k}{2}$. Now $N=2u(2u^2-u+1)$ and $\gcd(2u^2-u+1,u)=1$. The order of $G[u]$ is divisible only by primes dividing $u$ and divides $N$, hence divides $2u=k$. Therefore
\[
  0\ge\Bigl(\frac N2-|D|+\frac k2\Bigr)-(k-1)=\frac{k(k-1)(k-4)}{4},
\]
which is impossible for $k\ge6$. For $k=4$ we get $N=28$, $|D|=13$, $E_0\ge3$ and $|G[2]|\le4$. So $G[2]=\{0,t_1,t_2,t_3\}$, and each $t_i$ has $m_{t_i}=2$ rows without repeated elements. By Lemma~\ref{lem:rows}, the two rows of $t_i$ are $(\{a,b\},\{c,d\})$ and $(\{c,d\},\{a,b\})$ for a partition $\{a,b\}\cup\{c,d\}=A$. Since $t_i=-t_i$, the partition determines $t_i=a+b-c-d$, so distinct $t_i$ use distinct partitions. Thus all three partitions of $A$ into pairs have equal pair sums modulo $G[2]$. Subtracting two of these congruences gives $2(b-c)\in G[2]$ for some $b\ne c$ in $A$. Since $G/G[2]$ has order $7$, multiplication by $2$ is injective on it, so $b-c\in G[2]$ and $2b=2c$, contradicting the $B_2$ property.

\emph{Odd $k=2u-1$.} Then each $e_t$ is odd. Let $E_1$ be the number of $t\notin D$ with $e_t=1$. By \eqref{eq:sum}, $ut\in A-A=D$ for these $t$. Put $H=uG$ and $g=|G[u]|$, so $|H|=N/g$. Multiplication by $u$ has fibres of size $g$, so by Lemma~\ref{lem:subgroup}
\[
  E_1\le g\,|D\cap H|\le g\bigl(1+|H|/2\bigr)=\frac N2+g.
\]
On the other hand every other $t\notin D$ has $e_t\ge3$, so by \eqref{eq:b3budget} $E_1\ge\frac32(N-|D|)-\frac12(N-k)=N-\frac32|D|+\frac k2$. Since $k$ is odd, $k\mid N$, and $\gcd(k,u)=1$. So multiplication by $u$ is an automorphism of each $p$-primary component of $G$ with $p\mid k$, whence $k\mid|H|$ and $g\le N/k$. For $k\ge9$,
\[
  \Bigl(N-\frac32|D|+\frac k2\Bigr)-\Bigl(\frac N2+\frac Nk\Bigr)=\frac{k^3-9k^2+12k-10}{4}>0,
\]
a contradiction. For $k=5$: $N=55$, $u=3\nmid55$, so $g=1$ and $E_1\le|D|=21$, while $E_1\ge26$. For $k=7$: $N=154$, $u=4$, the $2$-primary part of $G$ has order $2$, so $g\le2$ and $E_1\le2|D|=86$, while $E_1\ge93$.

The tiling statement follows from Lemma~\ref{lem:tiling}.
\end{proof}

\begin{remark}
Theorem~\ref{thm:b3}, in both its group form and its tiling form (via Lemma~\ref{lem:tiling} for $r=2$), has been formally verified in Lean~4 with Mathlib, including the existence examples. The formal proof follows Section~\ref{sec:rows} for $r=2$ and this section, with minor variations in the case $k=4$ and in bounding $|G[u]|$; the Lean~4 formalization is archived at \doi{10.5281/zenodo.24763611} and included in the ancillary files.
Lemma~\ref{lem:tiling} for general $r$ is not formalized; for Theorem~\ref{thm:main} see Remark~\ref{rem:lean13}.
\end{remark}

%% file: sections/poly.tex
\section{The volume polynomial}\label{sec:poly}

The finite sum in the proof below expresses $N_r(k)$, for positive integers $k$, as a sum of products of binomial coefficients in $k$, so $N_r$ extends to a polynomial $N_r(X)\in\Q[X]$. By Lemma~\ref{lem:volume} it has degree $2r-1$ and leading coefficient $1/(r!(r-1)!)$.

\begin{proposition}\label{prop:poly}
For every $r\ge1$, $N_r(X)\in\Q[X]$ has $2r-1$ distinct complex roots. Its only real root is $X=0$, and $N_r(X)/X$ takes the value $1$ at $X=0$.
\end{proposition}

\begin{proof}
Let $n=r-1$ and write $(c)_j=c(c+1)\cdots(c+j-1)$. Since $\frac{(1-xy)^{k-1}}{(1-y)^k}=\frac{1}{1-y}\bigl(1+\frac{(1-x)y}{1-y}\bigr)^{k-1}$, extracting $[y^n]$ and then $[x^{n+1}]$ gives
\[
  N_r(k)=\sum_{j=0}^{n}\binom nj\binom{k-1}{j}\binom{k+n-j}{n+1}
  =\binom{k+n}{n+1}\,\HypF\!\left(\begin{matrix}-n,\;1-k,\;1-k\\ 1,\;-k-n\end{matrix};1\right),
\]
using $\binom nj\binom{k-1}j=\frac{(-n)_j(1-k)_j}{(j!)^2}$ and $\binom{k+n-j}{n+1}\big/\binom{k+n}{n+1}=\frac{(1-k)_j}{(-k-n)_j}$ for generic $k$. We apply the classical terminating transformation
\[
  \HypF\!\left(\begin{matrix}-n,a,b\\ d,e\end{matrix};1\right)=\frac{(e-b)_n}{(e)_n}\,
  \HypF\!\left(\begin{matrix}-n,\;d-a,\;b\\ d,\;1+b-e-n\end{matrix};1\right).
\]
For completeness: integrate ${}_2F_1(-n,a;d;\tau)$ against the beta density with parameters $(b,e-b)$, initially with positive real parts, after rewriting it by Pfaff's transformation as $(1-\tau)^n{}_2F_1(-n,d-a;d;\tau/(\tau-1))$, and use
\[
  \int_0^1(1-\tau)^n\Bigl(\frac{\tau}{\tau-1}\Bigr)^j\frac{\tau^{b-1}(1-\tau)^{e-b-1}}{B(b,e-b)}\,d\tau=\frac{(-1)^j(b)_j(e-b)_{n-j}}{(e)_n}=\frac{(b)_j(e-b)_n}{(e)_n(1+b-e-n)_j}.
\]
Both sides are rational in the parameters, so the identity holds away from zeros of $(d)_n$, $(e)_n$ and $(1+b-e-n)_n$, in particular for generic $k$ in the specialisation below (where $d=1$); since both sides of \eqref{eq:hyp} are polynomials in $k$, \eqref{eq:hyp} then holds identically. With $a=b=1-k$, $d=1$, $e=-k-n$, the prefactor becomes $\binom{k+n}{n+1}\frac{(-n-1)_n}{(-k-n)_n}=k$. Hence, as polynomials in $k$,
\begin{equation}\label{eq:hyp}
  N_r(k)=k\,\HypF\!\left(\begin{matrix}-n,\;k,\;1-k\\ 1,\;2\end{matrix};1\right).
\end{equation}

The continuous dual Hahn polynomials \cite{Wilson}, \cite[(9.3.1)]{KLS}, \cite[(18.26.2)]{DLMF} are
\[
  S_n(y^2;a,b,c)=(a+b)_n(a+c)_n\,\HypF\!\left(\begin{matrix}-n,\;a+iy,\;a-iy\\ a+b,\;a+c\end{matrix};1\right).
\]
For $a,b,c>0$ they are orthogonal on $(0,\infty)$ in the variable $\xi=y^2$, with respect to the positive measure $\bigl|\Gamma(a+iy)\Gamma(b+iy)\Gamma(c+iy)/\Gamma(2iy)\bigr|^2\,dy$, that is, with weight $w(\xi)=\bigl|\cdots\bigr|^2/(2\sqrt\xi)$ in $\xi$ \cite[(9.3.2)]{KLS}, \cite[Table~18.25.1, (18.25.6)--(18.25.8)]{DLMF}. Taking $a=b=\frac12$, $c=\frac32$ and $k=\frac12+iy$, \eqref{eq:hyp} reads
\[
  N_r(k)=\frac{k}{(1)_n(2)_n}\,S_n\Bigl(-\bigl(k-\tfrac12\bigr)^2;\tfrac12,\tfrac12,\tfrac32\Bigr),
\]
an identity of polynomials in $k$. Here $S_n$ has exact degree $n$ in $\xi$, since $(a+iy)_j(a-iy)_j=\prod_{i<j}\bigl((a+i)^2+y^2\bigr)$; the measure has infinite support and finite moments, as the weight decays like a power of $y$ times $e^{-\pi y}$. As a polynomial of degree $n$ orthogonal with respect to such a positive measure on $(0,\infty)$, $S_n(\xi)$ has $n$ distinct roots $\xi_1,\dots,\xi_n>0$. Each gives two non-real roots $k=\frac12\pm i\sqrt{\xi_j}$ of $N_r$, and these $2n$ roots are distinct. Together with $k=0$ they account for all $2n+1=2r-1$ roots. Finally, at $k=0$ the series in \eqref{eq:hyp} equals $1$.
\end{proof}

\begin{remark}\label{rem:checks}
For instance $N_2(k)=\frac{k(z+2)}{2}$ and $N_3(k)=\frac{k(z^2+10z+12)}{12}$ with $z=k(k-1)$. We also verified Proposition~\ref{prop:poly} and \eqref{eq:hyp} by exact computation for $r\le12$, and Lemma~\ref{lem:volume} by direct enumeration for $r\le4$, $k\le5$.
\end{remark}

%% file: sections/main-proof.tex
\section{Proof of Theorem~\ref{thm:main}}\label{sec:main}

For a nonzero integer $m$ and a finite set of primes $S$, the \emph{$S$-part} $[m]_S$ is the largest positive divisor of $m$ composed of primes in $S$. We use the following ineffective bound of Bugeaud, Evertse and Gy\H{o}ry, whose proof rests on the $p$-adic Thue--Siegel--Roth theorem (cf.\ \cite{Ridout}).

\begin{theorem}[{\cite[Thm.~2.1(i)]{BEG}}]\label{thm:BEG}
Let $f\in\Z[X]$ have degree $d\ge2$ and no multiple roots, let $S$ be a non-empty finite set of primes and $\varepsilon>0$. Then $[f(x)]_S\ll_{f,S,\varepsilon}|f(x)|^{1/d+\varepsilon}$ for all $x\in\Z$ with $f(x)\ne0$.
\end{theorem}

The implied constant in Theorem~\ref{thm:BEG} is ineffective. Since $|f(x)|\ll_f|x|^d$ for $x\ne0$, and since $[m]_\emptyset=1$, it follows, after renaming $\varepsilon$, that for every finite set of primes $S$,
\begin{equation}\label{eq:Spart}
  [f(x)]_S\ll_{f,S,\varepsilon}|x|^{1+\varepsilon}\qquad(x\in\Z\setminus\{0\},\ f(x)\ne0).
\end{equation}

\begin{proof}[Proof of Theorem~\ref{thm:main}]
Fix $r\ge2$ and a positive integer $c_r$ with $F(X)=c_rN_r(X)\in\Z[X]$, and write $F(X)=XQ(X)$. By Proposition~\ref{prop:poly}, $F$ and $Q$ have no multiple roots, $\deg F=2r-1\ge3$, $\deg Q=2r-2\ge2$, $Q(0)=c_r$, and $F(-j)\ne0$ for all integers $j\ge1$. Let $S_0$ be the set of primes dividing $c_r$, and let $S_+$ be the set of primes dividing $\prod_{j=1}^{r-1}F(-j)$.

Suppose the theorem fails. Then there are perfect $B_{2r-1}$ sets $A$ of sizes $k\to\infty$ in groups $G$, and passing to a subsequence we may assume that the residue $e\in\{0,\dots,r-1\}$ with $e\equiv-k\pmod r$ is constant. Put $u=(k+e)/r$, $N=|G|=N_r(k)$, $g=|G[u]|$ and $H=uG$, so that $g|H|=N$. All asymptotic notation refers to $k\to\infty$ with $r$ fixed.

\emph{Many shifts of minimal excess.} Let $\mathcal T=\{t\in G\setminus D: e_t<r\}$. By Lemma~\ref{lem:rows}, $rm_t=k+e_t$ with $e_t\ge0$, so $e_t\equiv-k\pmod r$; for $t\in\mathcal T$ we have $0\le e_t<r$, hence $e_t=e$ and $m_t=u$. Since every $e_t\ge0$, Lemmas~\ref{lem:goodshift} and \ref{lem:budget} show that at most $\mathcal{E}_r(k)/r=\frac{r-1}{r}N+O(k^{2r-2})$ shifts $t\notin D$ have $e_t\ge r$. Hence
\begin{equation}\label{eq:many}
  |\mathcal T|\ge N-|D|-\frac{r-1}{r}N-O(k^{2r-2})=\Bigl(\frac1r-o(1)\Bigr)N.
\end{equation}
By \eqref{eq:sum}, $u\,t\in eA-eA$ for every $t\in\mathcal T$.

\emph{Case $e=0$.} Then $ut=0$ for all $t\in\mathcal T$, so $|\mathcal T|\le g$. Every prime $p\mid g$ divides $u$, hence $k$. Since $g\mid N\mid F(k)=kQ(k)$, we have $v_p(g)\le v_p(k)+v_p(Q(k))$. As $Q\in\Z[X]$ and $p\mid k$, we have $Q(k)\equiv Q(0)=c_r\pmod p$, so $v_p(Q(k))=0$ unless $p\in S_0$. Hence
\[
  g=\prod_{p\mid g}p^{v_p(g)}\le\prod_{p\mid g}p^{v_p(k)}\cdot\prod_{p\mid g,\ p\in S_0}p^{v_p(Q(k))}\le k\,[Q(k)]_{S_0}\ll k^{2+\varepsilon},
\]
by \eqref{eq:Spart} applied to $f=Q$ and $x=k$; here $\deg Q=2r-2\ge2$, $Q$ has no multiple roots, and $Q(k)\ne0$ because $Q$ has no real root. This contradicts \eqref{eq:many}, since $N\gg k^{2r-1}$ and $2r-1\ge3$.

\emph{Case $e\ge1$.} Let $p\mid g$. Then $p\mid u$, so $k\equiv-e\pmod p$ and $F(k)\equiv F(-e)\pmod p$. Since $p\mid N\mid F(k)$, also $p\mid F(-e)$, so $p\in S_+$; the set $S_+$ is finite because each $F(-j)\ne0$. Since $g\mid N\mid F(k)$ and every prime factor of $g$ lies in $S_+$, we get $g\le[F(k)]_{S_+}\ll k^{1+\varepsilon}$ by \eqref{eq:Spart}, and so
\begin{equation}\label{eq:Hbig}
  |H|=N/g\gg k^{2r-2-\varepsilon}.
\end{equation}
Padding both sides by $r-1-e$ copies of one element shows $eA-eA\subseteq D$. So multiplication by $u$ maps $\mathcal T$ into $D\cap H$, with fibres of size at most $g$, and \eqref{eq:many} gives
\begin{equation}\label{eq:dense}
  \frac{|D\cap H|}{|H|}\ge\frac{|\mathcal T|}{g|H|}\ge\frac1r-o(1).
\end{equation}
We now bound $|D\cap H|$ from above in two ways. Let $s$ be the largest number of elements of $A$ in one coset of $H$.

First, write each $d\in D\cap H$ as $p_1+\dots+p_{r-1}-q_1-\dots-q_{r-1}$ with all $p_i,q_i\in A$. The first $2r-3$ of these elements determine the coset of $q_{r-1}$ modulo $H$, because $d\in H$. Hence $|D\cap H|\le k^{2r-3}s$.

Second, let $C$ be a coset of $H$ with $|A\cap C|=s$ and consider the $s\,|D\cap H|$ pairs $(a,d)$ with $a\in A\cap C$ and $d\in D\cap H$; then $x=a+d\in C\cap\bigl(rA-(r-1)A\bigr)$. Let $Y=(r-1)A-(r-2)A$, so $|Y|=O(k^{2r-3})$. If $x\notin Y$, then every representation $x=\sigma(P')-\sigma(Q')$ with $|P'|=r$, $|Q'|=r-1$ is reduced, and so by Lemma~\ref{lem:inj} it is unique. Writing $d=\sigma(P)-\sigma(Q)$, the representation $x=\sigma(P+a)-\sigma(Q)$ shows $a\in\supp P'$. Since $|\supp P'|\le r$, each $x\in C\setminus Y$ arises from at most $r$ values of $a$, and each $x\in Y\cap C$ from at most $s$. Since $d=x-a$ is determined by $(a,x)$,
\[
  s\,|D\cap H|\le r|C\setminus Y|+s|Y\cap C|\le r|C|+s|Y|,\qquad\text{so}\qquad |D\cap H|\le\frac{r|H|}{s}+O(k^{2r-3}).
\]
If $s\le k^{1/2}$, the first bound and \eqref{eq:Hbig} give $|D\cap H|/|H|\ll k^{-1/2+\varepsilon}$. If $s>k^{1/2}$, the second gives $|D\cap H|/|H|\le rk^{-1/2}+O(k^{-1+\varepsilon})$. Either way this contradicts \eqref{eq:dense} for large $k$.

The tiling statement follows from Lemma~\ref{lem:tiling}.
\end{proof}

\begin{remark}\label{rem:lean13}
The group form of Theorem~\ref{thm:main} has been formally verified in Lean~4 with Mathlib, conditional on two inputs stated as explicit hypotheses. The first is Theorem~\ref{thm:BEG}, a published result. The second is the separability part of Proposition~\ref{prop:poly}, proved above via continuous dual Hahn orthogonality. Neither the $p$-adic Thue--Siegel--Roth theorem nor that orthogonality is currently available in Mathlib. The remaining steps are machine-checked in the form used in the proof: the injectivity clause of Lemma~\ref{lem:inj} (and its surjectivity for perfect sets), the identity $|G|=N_r(k)$ of Lemma~\ref{lem:volume}, Lemmas~\ref{lem:rows} and~\ref{lem:goodshift}, the upper bound of Lemma~\ref{lem:budget}, the remaining polynomial facts, and the estimates of this section. Lemma~\ref{lem:tiling} is formalized only for $r=2$, so the tiling form of Theorem~\ref{thm:main} is not machine-checked.
\end{remark}